\documentclass[a4paper,11pt]{article}
\usepackage{graphicx}
\usepackage{amsmath,amssymb}
\usepackage{ulem}

\usepackage{color}
\usepackage{here}

\begin{document}
\setlength{\baselineskip}{15pt} 
\def\pot{\mathaccent"7017} 
\makeatletter
 \renewcommand{\theequation}{%
  \thesection.\arabic{equation}}
 \@addtoreset{equation}{section}
\makeatother

\newtheorem{remark}{Remark}[section]
\newtheorem{theo}{Theorem}[section]
\newtheorem{lemma}{Lemma}[section]
\newtheorem{prop}{Proposition}[section]
\newtheorem{assume}{Assumption}[section]
\newtheorem{cor}{Corollary}[section]
\newtheorem{example}{Example}[section]
\newtheorem{defi}{Definition}[section]
\newtheorem{conj}{Conjecture}[section]
\newtheorem{obs}{Observation}[section]

\def\ep{\varepsilon}
\def\ov{\overline}
\def\un{\underline}
\def\del{\partial}
\def\norm{\parallel}
\def\no{\noindent}
\def\lam{\lambda}
\def\dis{\displaystyle}
\def\bhat{\widehat}
\def\lap{\bigtriangleup}
\def\R{\mbox{\bf R}}
\def\C{\mbox{\bf C}}
\def\lg{\langle}
\def\rg{\rangle}

\newcommand{\Qed}{ $\square$ }

\title{
Multi-Layered Metastable Patterns 
in Mass-Conserving Reaction-Diffusion Shadow
Systems with Bistable Nonlinearity
}

\author{
	Hideo Ikeda\thanks{
		Department of Mathematics, University of Toyama, Toyama,
		930-8555, Japan,
		email: hideoikeda5@gmail.com}\;	
,
	Masataka Kuwamura\thanks{
		Corresponding author; 
		Graduate School of Human Development and Environment,
		Kobe University, Kobe 
		657-8501, Japan,
		email: kuwamura@main.h.kobe-u.ac.jp }\;
and
	Takashi Teramoto\thanks{
		Department of Data Science, Kyoto Women's University, Kyoto 605-8501, Japan, 
		email: teramotot@kyoto-wu.ac.jp}
}

\date{}


\maketitle

\begin{abstract}
		A reaction-diffusion shadow system is obtained from a reaction-diffusion system
		by letting the diffusion coefficient of one chemical component tend to infinity.
		In this paper, we study mass-conserving reaction-diffusion shadow systems with bistable nonlinearity,
		motivated by the interaction between a membrane-bound component with very small diffusion
		and a cytosolic component with very large diffusion in a cell.
		We prove that such a system has unstable stationary solutions with multiple internal transition layers,
		all of whose unstable eigenvalues are exponentially small.
		This suggests that the system has metastable patterns, in which
		the layers move with exponentially small speed.
		For a simple case, we derive an explicit formula for the layer speed
		and confirm it by accurate numerical simulations.
		We also compare the dynamics of the shadow system with that of the original reaction-diffusion system
		by accurate numerical simulations.
		The results of this paper provide insight into the dynamics of such systems,
		which is useful for understanding cell polarity formation.
\end{abstract}

\vspace{1ex}


\vspace{1ex}

\hspace{2.5cm} metastable patterns, multiple transition layers

\vspace{1ex}


\section{Introduction } \label{intro}

Mass-conserving reaction-diffusion systems with bistable nonlinearity
are useful models for studying cell polarity formation,
a key process in cell division and differentiation.
A typical system, proposed in \cite{MJE1}, is given by
\begin{equation}\label{a1}
	\left \{
	\begin{array}{rcl}
		u_t & = & \ep^2 u_{xx} + f(u,v)  \\[1ex]
		v_t & = & D v_{xx} - f(u,v)
	\end{array}
	\right.
\end{equation}
on the interval $0 < x < 1$ under the Neumann boundary conditions.
The diffusion coefficients $\ep^2$ and $D$ satisfy $0 < \ep^2 \ll D$.
Here, $u$ and $v$ represent the concentrations of
a membrane-bound component with very small diffusion
and a cytosolic component with very large diffusion in a cell, respectively.
The nonlinear term $f$ is a smooth cubic function such that
the ODE $u_t = f(u, v)$ is bistable in $u$ for $v$ in a suitable range.
Note that any smooth solution of \eqref{a1} satisfies
\[
\int_0^1 \left( u(x, 0) + v(x, 0) \right) dx =
\int_0^1 \left( u(x, t) + v(x, t) \right) dx
\quad \text{for all } t \geq 0
\]
under the Neumann boundary conditions.
Owing to this conservation law, \eqref{a1} is called
a mass-conserving reaction-diffusion system with bistable nonlinearity.

In our previous papers \cite{IK, KTI}, we showed that
\eqref{a1} has stable stationary solutions
with a single internal transition layer under general assumptions,
by using singular perturbation theory.
These solutions are obtained as limits of traveling front solutions
originating from the boundary of a finite interval.
In a biological context,
these stationary states with a single internal transition layer
represent a cell that has acquired front--back polarity
due to a directional stimulus applied to an unpolarized cell.

In contrast, it was suggested in the Discussion of \cite{MJE1}
that \eqref{a1} has multi-layered metastable patterns
for random initial data; that is,
the layers move with speed $O(e^{-C/\ep})$ for some constant $C>0$.
These patterns represent a cell that cannot establish front--back polarity
when stimuli are applied from multiple random directions.
From a biological viewpoint, it is expected that such patterns are unstable and
eventually approach a single-layered stable stationary solution.
Moreover, it is not easy to trace
the time evolution of such multi-layered metastable patterns
by numerical simulations.
Furthermore, the importance of a mathematical basis for understanding such patterns
was also pointed out in \cite{MJE1}.
However, as shown in \cite{CP1,CP2,HF,W1} (see \cite{W2} for a survey),
mathematical analysis of metastable patterns is quite delicate.
In fact, the linearized operator around them has
exponentially small eigenvalues of order $O(e^{-C/\ep})$ for some constant $C>0$;
since such eigenvalues are smaller than any power of $\ep$ as $\ep \to 0$,
their signs cannot be determined by asymptotic expansions in powers of $\ep$.

Because of these difficulties, we study, instead of \eqref{a1} itself,
its shadow system.
Shadow systems have been widely used to investigate the properties of the original
reaction-diffusion systems, starting with the pioneering works \cite{K, N0}.
In particular, shadow systems for mass-conserving reaction-diffusion equations
with bistable nonlinearity have been studied in \cite{GLM, MJE2}.
In our setting, the cytosolic component $v$ diffuses much faster than
the membrane-bound component $u$ (i.e., $\ep^2 \ll D$),
so it is natural to replace $v$ by its spatial homogenization.
More precisely, the shadow system of \eqref{a1} is obtained by letting $D \to \infty$:
\begin{equation}\label{a3}
	\left \{
	\begin{array}{rcl}
		u_{t} & = & \ep^2 u_{xx} + f(u,v),  \\[1ex]
		v_{t} & = & -\dis\int_0^1 f(u,v)\, dx,
	\end{array}
	\right.
\end{equation}
where $v=v(t)$ is the limit of $v(x,t)$ in \eqref{a1} as $D \to \infty$,
that is, the spatially homogenized $v$.
It is immediate that any smooth solution of \eqref{a3} satisfies
\[
\int_0^1 u(x, 0)\, dx + v(0) = \int_0^1 u(x, t)\, dx + v(t)
\quad \text{for all } t \geq 0
\]
under the Neumann boundary conditions.

The purpose of this paper is to show that \eqref{a3} can have
metastable patterns with multiple internal transition layers.
These patterns can be investigated through the local unstable manifold of
stationary solutions
constructed by assembling multiple solutions with a single transition layer
as elementary building blocks.
Moreover, on the basis of these mathematical results,
we provide numerical evidence that the original system \eqref{a1}
can also have metastable patterns.
First, we state the assumptions.

\begin{assume}\label{ass1}
{\rm (A1)} 
The ODE $u_t = f(u, v)$
is bistable in $u$ for each fixed $v \in I = (\un{v}, \ov{v})$.
That is, $f(u, v)=0$ has exactly three roots 
$h^-(v) < h^0(v) < h^+(v) $ for each $v \in I$ satisfying
\[
f_u ( h^{\pm}(v), v ) < 0
\ \ \
\text{and}
\ \ \ 
f_u ( h^{0}(v), v ) > 0. 
\]
{\rm (A2)} The function 
\[
J(v) = \int_{h^-(v)}^{h^+(v)} f(u, v)du \ \ \ ( v \in I)
\]
has an isolated zero at $v = v^* \in I$ such that 
\[
J'(v^*) = \int_{h^-(v^*)}^{h^+(v^*)} f_v(u, v^*)du \neq 0.
\]

\no
{\rm (A3)} \hspace{25mm}
$
f_u ( h^{\pm}(v), v ) < f_v ( h^{\pm}(v), v )  \ \ \ ( v \in I).
$
\end{assume}

The assumptions (A1), (A2) and (A3) were used in previous 
papers \cite{IK,KTI,MJE2}. 
Let
\[
\xi := \int_0^1 u(x, 0) dx + v(0) .
\]
Then, the conservation law
\begin{equation}\label{a5}
	\int_0^1 u(x, t) dx + v(t) \equiv \xi
\end{equation}
holds. According to \cite{IK,KTI}, for sufficiently smal $\ep >0$,
\eqref{a1} has stable stationary solutions with a single internal transition layer if $J'(v^*) > 0$. Our main result is summarized as follows:

\begin{figure}[ht!]
	\centering
	\includegraphics[width=8cm]{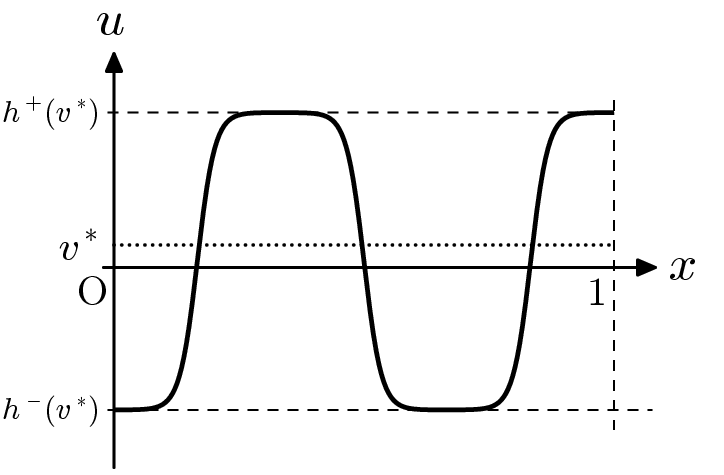}
	\caption{The $u$-component of an unstable three-layered stationary solution of \eqref{a3}
		for $J'(v^*)>0$.
		It consists of three stable single-layered stationary solutions joined together.
		A transition layer from $h^-(v^*)$ to $h^+(v^*)$ is called a jump-up transition layer,
		and one from $h^+(v^*)$ to $h^-(v^*)$ is called a jump-down transition layer.
		The three layers, from left to right, are jump-up, jump-down, and jump-up transition layers.
		The solid curve shows $u$, the dotted line shows $v^*$,
		and the dashed lines indicate $h^{\pm}(v^*)$ and $x=1$.}
	\label{fig01}
\end{figure}

\begin{theo}\label{th0}
	Suppose that $J'(v^*) > 0$.
	Then, for sufficiently small $\ep > 0$, \eqref{a3} has unstable stationary solutions
	with $n$ internal transition layers for each $n \geq 2$.
	Moreover, all the unstable eigenvalues, exactly $n-1$ eigenvalues, are of order $O(e^{-C/\ep})$ for some constant $C>0$.
\end{theo}

This result suggests that \eqref{a3} has metastable patterns with multiple internal transition layers:
solutions of \eqref{a3} on the local unstable manifold of such an unstable stationary solution
move with speed $O(e^{-C/\ep})$.
For a simple case, we can formally derive an explicit formula for the layer speed
and confirm it by accurate numerical simulations.
Specifically, we study two-layered metastable patterns of \eqref{a3}
with $f(u,v) = u(1-u^2) + v$, where $J'(v^*) > 0$ holds for $v^*=0$.
Our main observation concerning these metastable patterns is
summarized as follows:

\begin{obs}\label{con0}
	Let $f(u,v) = u(1-u^2) + v$.
	For sufficiently small $\ep > 0$,
	\eqref{a3} has two-layered metastable patterns
	whose layer positions $h_1$ and $h_2$ $(0 < h_1 < h_2 < 1)$ satisfy
	$h_2 - h_1 \approx 1/2$ and 
	\begin{equation}\label{con0eq}
		\dfrac{dh_1}{dt} \approx \dfrac{dh_2}{dt}
		\approx
		6\sqrt{2}\,\ep \left( e^{-2\sqrt{2}(1-h_2)/\ep} - e^{-2\sqrt{2}h_1/\ep} \right).
	\end{equation}
	Moreover, for sufficiently large $D$, the dynamics of \eqref{a1}
	is well approximated by that of \eqref{a3}, and hence
	\eqref{a1} also has two-layered metastable patterns
	whose layer positions $h_1$ and $h_2$ satisfy $h_2 - h_1 \approx 1/2$ and \eqref{con0eq}.
\end{obs}

Note that the right-hand side of \eqref{con0eq}, which is expected to describe the layer motion
in \eqref{a1} as well, does not depend on $D$.
This observation suggests that, for sufficiently large $D$, the diffusion term for the $v$-component in \eqref{a1}
serves only to preserve the form of the layered patterns;
it affects neither the motion of the layers nor the time required for the transition to a single-layered state.
Moreover, since the layers move extremely slowly, with speed $O(e^{-C/\ep})$,
this suggests that front--back polarity of an unpolarized cell
may take an extremely long time to be established
when the cell is subjected to stimuli from random directions.

The organization of this paper is as follows.
In the next section, we construct stationary solutions of \eqref{a3}
with a single internal transition layer, which is a building block 
to make multiple-layered stationary solutions.
In Section \ref{stability}, we give the stability criterion of the single-layered stationary solutions of \eqref{a3}. 
In Section 4, we construct multi-layered stationary solutions of 
\eqref{a3} and
show the instability of them. 
In Section 5, we show that \eqref{a3} with a specific cubic nonliearity
$f(u,v) = u(1-u^2) + v$
has two-layered metastable pattens with the aid of accurate numerical 
simulations.
Moreover, for this nonlinearity, our numerical simulations indicate that
the dynamics of \eqref{a1} is well approximated by that of \eqref{a3}
for sufficiently large $D$, suggesting that \eqref{a1} has two-layered metastable patterns.
These results lead us to formulate several conjectures
on the dynamics of \eqref{a1} and \eqref{a3} for a general bistable nonlinearity.
Section \ref{conclude} is devoted to concluding remarks.

\section{Existence of single transition layer solutions } \label{existence} 

\noindent
In this section, we consider single transition layer solutions of 
\begin{equation}\label{b1x}
\left \{
\begin{array}{l}
\ep^2 u_{xx} +  f(u,v) = 0, \quad  x \in (0,1) \\[1ex]
\dis\int_0^1 f(u(x), v) dx = 0, \\[3ex]
u_x(0) = u_x(1) = 0
\end{array} 
\right.
\end{equation}
satisfying 
\begin{equation}\label{b2}
\xi = v + \int_0^1 u(x) dx 
\end{equation}
for a given constant $\xi$ with 
\begin{equation}\label{b3}
	h^-(v^*) + v^* < \xi < h^+(v^*) + v^*
\end{equation}
under the assumptions (A1) and (A2).

\begin{theo}\label{th1}
	Assume (A1) and (A2).
	For any given $\xi$ satisfying \eqref{b3}, there exists $\ep_1 >0$ such that 
	\eqref{b1x} has a 
	family of solutions
	$(u^{\ep}(x), v^{\ep})$
	satisfying 
	\[
		\xi =  v^\ep + \int_0^1  u^\ep(x) dx 
	\]
	for $0 < \ep < \ep_1$. They satisfy 
	$$
	\lim_{\ep \to 0} u^\ep(x)  =  U^*(x) \ \mbox{uniformly on} \ [0, x^* - \sigma]
	\cup [x^* + \sigma, 1]
	$$
	for any $\sigma$ with $0 < \sigma < \min(x^*, 1-x^*)$, and 
	$\dis\lim_{\ep \to 0} v^\ep  =  v^* $,
	where 
\[
	U^*(x) = 
	\left \{
	\begin{array}{l}
		h^-(v^*)  \ \ \ (0 \leq x \leq x^*) \\[1ex]
		h^+(v^*)  \ \ \ (x^* < x \leq 1) 
	\end{array} 
	\right.
\]
and 
\[
	x^* := \dis\frac{ h^+(v^*) + v^* - \xi}{h^+(v^*) - h^-(v^*)}.
\]
\end{theo}

\begin{remark}\label{rem00} \rm
This theorem gives stationary solutions with a jump-up transition layer.
Similarly, we can construct stationary solutions with a jump-down transition layer.	
\end{remark}

Since we can prove this theorem in the same way as in \cite{KTI},
we omit the proof.
Here, we briefly outline the strategy of the proof.

Note that the second equation in \eqref{b1x} follows directly from
the first and third.
Therefore, it suffices to consider
\begin{equation}\label{b1}
	\left\{
	\begin{array}{l}
		\ep^2 u_{xx} + f(u,v) = 0, \quad x \in (0,1), 	
		\\[1ex]
		u_x(0) = 0 = u_x(1),
	\end{array}
	\right.
\end{equation}
together with the conservation law \eqref{b2}.

We assume that a solution $u$ of \eqref{b1} has a sharp jump-up transition layer
at $x = x^*(\ep) \in (0,1)$.
Since $v$ is a constant depending on $\ep$, we assume that
$v(\ep) \in I$ and $x^*(\ep)$ have the expansions
\[
	v(\ep) = v_0 + \ep v_1 + O(\ep^2)
\]
and
\[
	x^*(\ep) = x_0 + \ep x_1 + O(\ep^2)
\]
for small $\ep > 0$, where
$I = (\un{v}, \ov{v})$ is given in assumption (A1).
We divide the interval $[0, 1]$ into two subintervals $[0, x^*(\ep)]$ and $[x^*(\ep), 1]$,
and consider the following two boundary value problems:
\begin{equation}\label{b6}
	\left \{
	\begin{array}{l}
		\ep^2 u_{xx} + f(u, v) = 0, \quad x \in (0, x^*(\ep)),   \\[1ex]
		u_x(0) = 0, \quad u(x^*(\ep)) = \alpha,
	\end{array}
	\right.
\end{equation}
and
\begin{equation}\label{b7}
	\left \{
	\begin{array}{l}
		\ep^2 u_{xx} + f(u, v) = 0, \quad x \in (x^*(\ep), 1), \\[1ex]
		u(x^*(\ep)) = \alpha, \quad u_x(1) = 0,
	\end{array}
	\right.
\end{equation}
where $\alpha$ is a fixed constant satisfying $h^-(v_0) < \alpha < h^+(v_0)$ with $v_0 \in I$.
By the singular perturbation method, we can show the existence of solutions
of \eqref{b6} and \eqref{b7} for sufficiently small $\ep>0$.
Then, we determine $x^*(\ep)$ and $v(\ep)$ from the $C^1$-matching condition
\[
	u_x(x^*(\ep)-0) = u_x(x^*(\ep)+0)
\]
and the conservation law \eqref{b2}.
This leads to the existence of solutions of \eqref{b1} with \eqref{b2}
having a single transition layer (see, also \cite{I}).

\section{Stability criterion of single transition layer solutions} \label{stability} 

The following theorem shows that the stability of the single-layered stationary solutions
given by Theorem~\ref{th1} is determined by the sign of $J'(v^*)$.

\begin{theo}\label{th2}
	Assume (A1), (A2), and (A3). For sufficiently small $\ep >0$,
	the solutions
	$(u^{\ep}(x), v^{\ep})$ 
	given by Theorem~\ref{th1} 
	are stable if $J'(v^*) > 0 $, whereas unstable if $J'(v^*) < 0 $.
\end{theo}

\begin{remark}\label{rem01} \rm
	This theorem gives a stability criterion for stationary solutions with a jump-up transition layer. This criterion also holds for
	stationary solutions with a jump-down transition layer.	
\end{remark}

We can prove this thereom in the same way as \cite{KTI}, and 
we only give an outline here.

For the stability analysis of $(u^\ep(x), v^\ep)$,
we consider the linearized eigenvalue problem of \eqref{a3}
at $(u^\ep(x), v^\ep)$ given by
\begin{equation}\label{c1}
\left\{
\begin{array}{l}
	L^\ep \varphi^\ep + b^\ep f_v^\ep  = \lambda^\ep \varphi^\ep
\\[1ex]
	- \dis\int_0^1 f_u^\ep \varphi^\ep dx - b^\ep \dis\int_0^1 f_v^\ep dx
	= \lambda^\ep b^\ep
\\[3ex]
 \varphi^\ep_x(0) = 0 = \varphi^\ep_x(1)
\end{array}
\right.
\end{equation}
with the constrained condition 
\begin{equation}\label{c2}
\dis\int_0^1 \varphi^\ep dx + b^\ep = 0,
\end{equation}
where 
$f_u^\ep = f_u ( u^\ep(x), v^\ep )$, 
$f_v^\ep = f_v ( u^\ep(x), v^\ep )$, 
and 
\[
L^\ep := \ep^2 \dis\frac{d^2}{dx^2} + f_u ( u^\ep(x), v^\ep ).
\]
Note that \eqref{c2} is naturally derived from the conservation law \eqref{a5}. Moreover, integrating the first equation in \eqref{c1} over \([0, 1]\) and using the third equation, 
we obtain the second equation in \eqref{c1} via \eqref{c2}.
Therefore, we only need to consider 
\begin{equation}\label{c3}
	\left\{
	\begin{array}{l}
		L^\ep \varphi^\ep + b^\ep  f_v^\ep = \lambda^\ep \varphi^\ep
		\\[1ex]
		\varphi^\ep_x(0) = 0 = \varphi^\ep_x(1)
	\end{array}
	\right.
\end{equation}
with the constrained condition \eqref{c2}.

In what follows, 
we use the notations
\begin{equation}\label{c4}
f_u^*(x) = f_u( U^*(x), v^*) \ \ 
\text{and} \ \ 
f_v^*(x) = f_v( U^*(x), v^*),
\end{equation}
where $U^*(x) = \dis\lim_{\ep \to 0} u^\ep(x)$ and 
$v^* = \dis\lim_{\ep \to 0} v^\ep$.
From the assumptions (A1) and (A3), we have
\begin{equation}\label{c5}
f_u^*(x) < 0 \ \  \ \ ( 0 \leq x \leq 1)
\end{equation}
and
\begin{equation}\label{c6}
f_v^*(x) - f_u^*(x) > 0 \ \  \ \ ( 0 \leq x \leq 1),
\end{equation}
respectively. Moreover, we denote the inner product in 
$L^2(0,1)$ by $\lg \, \cdot \, , \, \cdot \, \rg$.

We denote by $\mu_j^\ep$ $(j =0,1,2 \cdots )$ the eigenvalues of 
$L^\ep : L^2(0, 1) \to L^2(0, 1)$ under the Neumann boundary condition;
\[
\sigma(L^\ep) = \{ \mu_j^\ep \}_{j=0}^\infty,  \ \ \ 
\mu_0^\ep > \mu_1^\ep > \cdots > \mu_j^\ep \to - \infty \quad (j \to \infty).
\]
Noting \eqref{c5}, we define
\[
	\nu = \min\{ \mu_*  , \ \inf_{0 \leq x \leq 1} (- f_u^*(x) ) \} /2  > 0,
\]
where $\mu_*$ is a constant independent of $\ep$ 
with $ \mu_1^\ep <  -\mu_* < \mu_0^\ep$
in \cite[Proposition 3.2(i)]{KTI}.
We consider the eigenvalues of \eqref{c3} in
$\Lambda_* = 
\{ \, \lambda \in \C \  | \ \mbox{\rm Re} \lambda > - \nu \, \}$.

Decomposing $\varphi^\ep = a^\ep \phi_0^\ep + w^\ep$,
the eigenvalue problem \eqref{c3} is rewritten as

\begin{equation}\label{d9}
	\left \{
	\begin{array}{l}
		a^\ep(\mu_0^\ep - \lambda^\ep) = - b^\ep \lg 1, f_v^\ep \phi^\ep_0 \rg  \\[2ex]
		( L^\ep - \lambda^\ep ) w^\ep = - b^\ep P^\ep f_v^\ep,
	\end{array} 
	\right. 
\end{equation}

\no
where $(\mu_0^\ep, \phi_0^\ep(x))$ is the principal eigenpair of
$L^\ep$, $a^\ep \in \mbox{\bf C}$, $w^\ep$ satisfies $\lg w^\ep, 
\phi_0^\ep \rg =0$, and $P^\ep$ is the orthogonal projection
onto the orthogonal complement of $\phi_0^\ep$. 
Since
\begin{equation}\label{d10}
	a^\ep \int_0^1 \phi_0^\ep dx + \int_0^1 w^\ep dx  +  b^\ep  = 0
\end{equation}
holds by \eqref{c2} and 
$\lambda^\ep \in \Lambda_* \subset \Lambda$, it follows from \cite[Proposition 3.2(ii)]{KTI} that
\begin{equation}\label{d11}
	w^\ep = - b^\ep ( L^\ep - \lambda^\ep )^{-1} P^\ep f_v^\ep .
\end{equation}

In what follows, we normalize $b^{\ep}$ so that $b^{\ep} = 1$.
In fact, 
if $b^\ep = 0$, then
$w^\ep \equiv 0$ and $a^\ep =0$ by \eqref{d10} and  \eqref{d11}, 
which implies $\varphi^\ep = a^\ep \phi_0^\ep + w^\ep \equiv 0$.

Applying the same lines of argument to investigate the 
behavior of $\lambda^\ep$ in $\Lambda_*$ as in \cite{KTI}, 
we find that the stability of $(u^\ep(x), v^\ep)$ is 
determined by a critical eigenvalue satisfying
$\lim_{\ep \to 0} \lambda^\ep = 0$.
By \cite[Proposition 3.2(ii)]{KTI} and \eqref{d11}, we have
\[
w^* = \lim_{\ep \to 0} w^\ep = - f_v^*/f_u^*
\]
when $\lim_{\ep \to 0} \lambda^\ep = 0$, 
where $f_u^*$ and $f_v^*$ are given by \eqref{c4}.
Then, it follows from \cite[Proposition 3.1(i)]{KTI} and \eqref{d10}
that 
$$
\begin{array}{rcl}
	\dis\lim_{\ep \to 0} a^\ep \sqrt{\ep} & = & - \dis\lim_{\ep \to 0} 
	\dis\frac{  \dis\int_0^1 w^\ep dx  +   1 }
	{ \dis\frac{1}{\sqrt{\ep}} \int_0^1 \phi_0^\ep dx }
	\\[5ex]
	& = &
	\dis\frac{1 }
	{ \kappa^* (h^+(v^*) - h^-(v^*))}  \int_0^1 \dis\frac{f_v^* - f_u^*}{f_u^*} dx,
\end{array}
$$
where 
\[
	\kappa^* = \left( \int_{-\infty}^\infty Q_\zeta(\zeta)^2 d\zeta  \right)^{-1/2}
\]
and $Q=Q(\zeta)$ is the solution of 
$$
\left \{
\begin{array}{l}
	Q_{\zeta \zeta} + f( Q, v^*) = 0, \\[1ex]
	Q(\pm \infty) = h^{\pm}(v^*), \ \ Q(0) = h^0(v^*). 
\end{array} 
\right.
$$
Moreover, it follows from \cite[Proposition 3.1(ii)]{KTI} that
$$
\dis\lim_{\ep \to 0} \left\lg 1, \left(\frac{\phi_0^\ep}{\sqrt{\ep}} \right) \! f_v^\ep \right\rg = 
\kappa^* J'(v^*).
$$
Therefore, noting $\mu_0^\ep = O(e^{-C/\ep})$ for some $C>0$ 
by \cite[Proposition 3.1(i)]{KTI}, it follows from the
first equation of \eqref{d9} that
\[
	\lambda^\ep = \frac{1}{a^\ep} \lg 1, f_v^\ep \phi^\ep_0 \rg + \mu_0^\ep = 
	\ep (\kappa^*)^2 \cdot \dis\frac{ h^+(v^*) - h^-(v^*) }{  \dis\int_0^1 \dis\frac{f_v^* - f_u^*}{f_u^*} dx } 
	\cdot J'(v^*) + o(\ep)
\]
as $\ep \to 0$, which characterize the behavior of $\lambda^\ep$ satisfying $\lim_{\ep \to 0} \lambda^\ep = 0$.
Thus, noting \eqref{c5} and 
\eqref{c6}, we see that the assertion of Theorem~\ref{th2} is true.

\begin{remark} \rm
Theorem~\ref{th2} shows that the sign of $J'(v^*)$ gives a stability criterion for $(u^{\ep}(x), v^{\ep})$.
Note that the proof of Theorem~\ref{th2} does not require the Lax--Milgram theorem
to guarantee the existence of eigenfunctions, which was used in \cite{N1}.
In contrast, for single-layered stationary solutions of the full system \eqref{a1},
the Lax--Milgram theorem cannot be applied, and the Evans function method was used in \cite{IK}
to show that the sign of $J'(v^*)$ gives a stability criterion.

\end{remark}

\section{Stability analysis of multi-layered solution}

We can construct a solution of \eqref{b1x} with $n$ transition layers on $[0,1]$
from a solution with a single transition layer on $[0,1]$:
we shrink it by a factor of $1/n$ in the $x$-direction and
extend it to $[0,1]$ by repeated even reflections.
Note that this construction requires rescaling the
diffusion coefficient of \eqref{b1x}.
The arguments in \cite{N1} can be applied to the analysis in this section.

\begin{prop}\label{prop1}
(Folding Up Principle) 
Let $W(x; \ep)$ denotes a solution of \eqref{b1x} for $\ep = \ep$. 
For any given $n \in {\bf N}$ and $\tilde{\ep} > 0$, we define
$$
R^n(W( \, \cdot \, ; \tilde{\ep}) )(x)
=
\left \{
\begin{array}{lr}
	W(n(x-\dfrac{j}{n}) ; \tilde{\ep} ) & (j : even) \\[2ex]
	W(n(\dfrac{j+1}{n} - x ) ; \tilde{\ep}) & (j : odd)
\end{array} 
\right.
$$
for $ j/n \leq x \leq (j+1)/n$ and $j =0,1,2, \cdots, n-1$.
Then, 
$R^n(W( \, \cdot \, ; \tilde{\ep}) )(x)$ is a solution of \eqref{b1x} for $\ep = \tilde{\ep}/n$.
\end{prop}

Applying the folding up principle to the single-layered solution in Theorem~\ref{th1}, we obtain the following result:

\begin{cor}
Let $W(x ; \ep) = (u^\ep(x), v^\ep)$ be 
the single-layered solution in Theorem~\ref{th1}.
For any given $n \in {\bf N}$ and $\ep \in I_n := (0, \ep_1/n)$, 
$$
(u^n(x ; \ep),  v^n(\ep)) := R^n( W( \, \cdot \, ; n\ep) ) 
$$
is a $n$ layered-solution of \eqref{b1x}.
We call $(u^n(x ; \ep),  v^n(\ep))$
normal $n$-layered solution, or simply, $n$-layer solution.
\end{cor}

We consider the linearized eigenvalue problem of 
\eqref{a3} at $(u^n(x ; \ep),  v^n(\ep))$
given by
\begin{equation}\label{e1}
	\left\{
	\begin{array}{l}
	  \mathcal{L}^{\ep, n} (w , \eta) 
	      = \lambda^\ep ( w, \eta ) 
		\\[1ex]
		   w_x(0) = 0 = w_x(1)
	\end{array}
	\right.
\end{equation}
with the constrained condition 
\begin{equation}\label{e2}
	\dis\int_0^1 w dx + \eta = 0,
\end{equation}
where 
$f_u^{\ep,n} = f_u ( u^n(x ;\ep), v^n(\ep) )$, 
$f_v^{\ep,n} = f_v ( u^n(x ;\ep), v^n(\ep) )$, 
$$
\mathcal{L}^{\ep, n} (w , \eta) 
:= (L^{\ep,n} w + f_v^{\ep,n} \eta, \ 	- \dis\int_0^1 f_u^{\ep,n} w dx - \eta \dis\int_0^1 f_v^{\ep,n} dx ),
$$
and 
\[
L^{\ep,n} := \ep^2 \dis\frac{d^2}{dx^2} + f_u ( u^n(x ;\ep), v^n(\ep) ).
\]

Note that \(L^{\epsilon ,n}\) with the Neumann boundary condition is a self-adjoint operator on \(L^2[0,1]\), and hence all of its eigenvalues are real.
The following result characterizes the asymptotic properties of 
the eigenvalues of $L^{\ep, n}$, which plays a key role to 
study \eqref{e1} with \eqref{e2}.

\begin{lemma}\label{lem1}
Let $\{ \zeta_j^\ep, \varphi_j^\ep \}_{j=0}^\infty$ 
be the complete orthonormal set of eigenvalues and eigenfunctions
of $L^{\ep,n}$ on $L^2[0,1]$ under the Neumann boundary condition. \\
(1) \
$\zeta_0^\ep, \zeta_1^\ep, \cdots \zeta_{n-1}^\ep$
$(\zeta_0^\ep > \zeta_1^\ep > \cdots > \zeta_{n-1}^\ep)$
are critical eigenvalues satisfying 
$0 <  \zeta_j^\ep \leq Ce^{-\gamma/\ep}$ 
$(j=0,1, \cdots, n-1)$, where $C$ and $\gamma$ are positive constants 
independent of $\ep$. \\
(2) \
$\zeta_j^\ep$ $(j \geq n)$ 
satisfy
$ 0 > -\Delta > \zeta_n^\ep > \zeta_{n+1}^\ep > \cdots$,
where $\Delta$ is a positive constant
independent of $\ep$. \\
(3) \ $\varphi_j^\ep$ has exactly $j$ zeros in $(0,1)$.
\end{lemma}

{\bf Proof}. The assertions of (1) and (2) were proved by \cite{N1}.
(3) follows from the 
Sturm-Liouville theory (see, e.g., \cite{CL}).

\vspace{5mm}

We introduce the operator $D^n$ on $L^2[0,1]$ 
to investigate 
the spatial symmetry of the eigenfunctions $\varphi_j^\ep$.
For $W \in L^2[0,1]$, we define
$$
D^n(W)(x) 
=
\left \{
\begin{array}{lr}
	W(x-\dfrac{j}{n}) & (j : even) \\[2ex]
	W(\dfrac{j+1}{n} - x ) & (j : odd)
\end{array} 
\right.
$$
for $ j/n \leq x \leq (j+1)/n$ and $j =0,1,2, \cdots, n-1$.
$D^n(W)(x)$ is a function on the interval $[0, 1]$ by folding the function $W(x)$ -- defined on $[0, 1]$ and restricted to the interval $[0, 1/n]$ -- $n$ times.

\begin{defi}\label{def1}
When $f(x) \in L^2[0,1]$ satisfies $D^n(f) = f$, $f$ is said to be $D^n$-symmetric.
\end{defi}

Noting that $f_u ( u^n(x ;\ep), v^n(\ep) )$, the potential term of 
$L^{\ep, n}$, is $D^n$-symmetric since
$u^n(x ;\ep)$ and $v^n(\ep)$ are $D^n$-symmetric, we obtain the 
following result.

\begin{lemma}\label{lem2}
Let $\{\varphi_{j_k}^{\ep}\}_{k=0}^{\infty}$, $j_0<j_1<j_2<\cdots$,
be the subsequence of $\{\varphi_j^{\ep}\}_{j=0}^{\infty}$
consisting of all $D^n$-symmetric eigenfunctions,
and set $J = \{ j_k : k=0,1,2,\dots \}$.  
Then $L^2(0,1) = X^+ \oplus X^-$, where
\[
X^+ = \overline{\operatorname{span}\{\varphi_{j}^{\ep} : j \in J\}}
\quad \text{and} \quad
X^- = \overline{\operatorname{span}\{\varphi_{j}^{\ep} : j \notin J\}}
\]
are the closed subspaces of $L^2(0,1)$ spanned by the $D^n$-symmetric eigenfunctions
and by the remaining eigenfunctions, respectively.
\end{lemma}

\begin{theo}\label{th3}
The linearized eigenvalue problem \eqref{e1} with \eqref{e2} has
critical eigenvalues 
$\{ \lambda_0^\ep, \lambda_1^\ep, \cdots, \lambda_{n-1}^\ep \}$
satisfying 
$$
\lambda_0^\ep = \ep (\kappa^*)^2 \cdot \dis\frac{ h^+(v^*) - h^-(v^*) }{  \dis\int_0^1 \dis\frac{f_v^* - f_u^*}{f_u^*} dx }
\cdot J'(v^*) + o(\ep)
$$
and 
$$
0 <  \lambda_j^\ep \leq Ce^{-\gamma/\ep} \ \ 
(j=1, 2, \cdots, n-1), 
$$
where $C$ and $\gamma$ are positive constants 
independent of $\ep$. The real parts of the remaining eigenvalues 
are negative and of order $O(1)$ as $\ep \to 0$.
This implies that the normal $n$-layered solutions 
$(u^n(x ; \ep),  v^n(\ep))$ are unstable and their unstable eigenvalues are
of $O(e^{-\gamma/\ep})$ 
if $J'(v^*) > 0$ for $\ep \in I_n$ and $n \geq 2$.
\end{theo}

{\bf Proof} \ Let $P^+$ is a projection operator from $L^2[0,1]$ to $X^+$.
By using the decomposition $w = w^+ + w^-$, $w^+ = P^+ w \in X^+$,
$w^- = (I-P^+)w \in X^-$, 
the eigenvalue problem \eqref{e1} with \eqref{e2} is
decomposed into two independent eigenvalue problems as follows:
\begin{equation}\label{e3}
	\left\{
\begin{array}{l}
	L^{\ep, n} w^+ + f_v^{\ep,n} \eta 
	= \lambda w^+
	\\[1ex]
		- \dis\int_0^1 f_u^{\ep,n} w^+ dx - \eta \dis\int_0^1 f_v^{\ep,n} dx
	= \lambda \eta
	\\[3ex]	
	w^+_x(0) = 0 = w^+_x(1)
\end{array}
\right.	
\end{equation}
with the constrained condition 
\begin{equation}\label{e4}
	\dis\int_0^1 w^+ dx + \eta = 0,
\end{equation}
and 
\begin{equation}\label{e5}
	\left\{
	\begin{array}{l}
		L^{\ep, n} w^- = \lambda w^-
		\\[1ex]
		w^-_x(0) = 0 = w^-_x(1)
	\end{array}
	\right.
\end{equation}
with no constrained condition.
In fact, $L^2[0,1] \times \R= (X^+ \times \R) \oplus (X^- \times \{0\})$
is invariant under $\mathcal{L}^{\ep, n}$, $L^{\ep,n} P^+ = P^+ L^{\ep,n}$, and 
$$
\dis\int_0^1 f_u^{\ep,n} w^- dx = \dis\int_0^1 f_v^{\ep,n} w^- dx = 0
$$
and
$$
\dis\int_0^1 w^- dx = \dis\int_0^1 1 \cdot w^- dx = 0 
$$
by $f_u^{\ep,n}, f_v^{\ep,n}, \eta, 1 \in X^+$. 

First, we consider \eqref{e5}.
It follows from Lemmas~\ref{lem1} and \ref{lem2} that 
$\varphi^\ep_j $ corresponding to 
$\zeta^\ep_j$ $(j=1,2, \cdots, n-1)$ in Lemma~\ref{lem1} 
satisfy $\varphi^\ep_j \in X^-$,
because $\varphi^\ep_j$ has 
$j \ (<n)$ zeros in $(0,1)$.
Therefore, 
\eqref{e5} has eigenvalues $\zeta^\ep_j$ $(j=1,2, \cdots, n-1)$.
They are critical eigenvalues of \eqref{e1} with \eqref{e2}, and we denote
$\zeta^\ep_j$ by $\lambda_j^\ep$. 
Recalling that $L^{\ep,n}$ is self-adjoint, the other eigenvalues of 
\eqref{e5} are negative and of order $O(1)$ as $\ep \to 0$.

Next, we consider \eqref{e3} with \eqref{e4}. 
Recalling that \eqref{c1} with \eqref{c2} was reduced to 
\eqref{c3} with \eqref{c2} in Section~\ref{stability}, 
\eqref{e3} with \eqref{e4} is equivalent to 
\begin{equation}\label{e6}
	\left\{
	\begin{array}{l}
		L^{\ep, n} w^+ + f_v^{\ep,n} \eta 
		= \lambda w^+  \ \ \ ( 0 < x < 1)
		\\[1ex]
	\dis\int_0^1 w^+ dx + \eta = 0
		\\[3ex]	
		w^+_x(0) = 0 = w^+_x(1).
	\end{array}
	\right.	
\end{equation}
Moreover, we immediately find that \eqref{e6} is equivalent to 
\begin{equation}\label{e7}
	\left\{
	\begin{array}{l}
		L^{\ep, n} w^+ + f_v^{\ep,n} \eta 
		= \lambda w^+ \ \ \ ( 0 < x < 1/n)
		\\[1ex]
		\dis\int_0^{1/n} w^+ dx + \eta = 0
		\\[3ex]	
		w^+_x(0) = 0 = w^+_x(1/n).
	\end{array}
	\right.	
\end{equation}
Noting that $\ep \to 0$ implies $\ep \in I_n = (0, \ep_1/n)$,
as seen in Section~\ref{stability} concerning \eqref{c3} with
\eqref{c2}, we find that \eqref{e7} has a critical eigenvalue
$$
\lambda_0^\ep = \ep (\kappa^*)^2 \cdot \dfrac{ h^+(v^*) - h^-(v^*) }{  \dis\int_0^1 \dfrac{f_v^* - f_u^*}{f_u^*} dx } 
\cdot J'(v^*) + o(\ep),
$$
and the real parts of the 
remaining eigenvalues 
are negative and of order $O(1)$ as $\ep \to 0$.

Thus, we see that the normal $n$-layered solutions 
$(u^n(x ; \ep),  v^n(\ep))$ are unstable and their unstable eigenvalues are
of $O(e^{-\gamma/\ep})$ 
if $J'(v^*) > 0$ for $\ep \in I_n$ and $n \geq 2$
by \eqref{c5} and \eqref{c6}.
\Qed

\section{Dynamics of multi-layers} \label{Dynamics}

We investigate the dynamics of \eqref{a3}
around the normal $n$-layered solutions $(u^n(x;\ep),\, v^n(\ep))$
when $J'(v^*)>0$ for $\ep\in I_n$.
Here, we suppose 
\begin{equation}\label{p1}
	f(u,v) = u(1-u^2) + v.
\end{equation}
That is, we consider
\begin{equation}\label{h1}
	\left \{
	\begin{array}{rcl}
		u_{t} & = & \ep^2 u_{xx} + u(1-u^2) + v    \\[1ex]
		v_{t} & = &  - \dis\int_0^1 u(1-u^2) dx - v ,
	\end{array}
	\right.
\end{equation}
which enables us to study the dynamics around
$(u^n(x;\ep),\, v^n(\ep))$ in detail.
For simplicity, we consider the case $n=2$,
that is, $(u^2(x;\ep),\, v^2(\ep))$ satisfying
\begin{equation}\label{p2}
	\int_0^1 u^2(x;\ep)\,dx = 0 \quad\text{and}\quad v^2(\ep) = 0,
\end{equation}
which implies that solutions on the unstable manifold of
$(u^2(x;\ep),\, v^2(\ep))$ satisfy the conservation law
\begin{equation}\label{p3}
	\int_0^1 u(x,t)\,dx + v(t) \equiv 0.
\end{equation}
Moreover, we compare the dynamics of the shadow system \eqref{h1}
with that of the full system
\begin{equation}\label{h2}
	\left \{
	\begin{array}{rcl}
		u_t & = & \ep^2 u_{xx} + u(1-u^2) + v   \\[1ex]
		v_t & = & D v_{xx} - u(1-u^2) - v
	\end{array}
	\right.
\end{equation}
through accurate numerical simulations.

\subsection{Derivation of ODEs}

We formally derive the ODEs that describe the dynamics of \eqref{h1} on
the local unstable manifold of the stationary solution $(u^2(x;\ep), v^2(\ep))$
satisfying \eqref{p2}.
In the derivation, we use some results from \cite{KEM},
which can also be obtained from properties of the Jacobi elliptic function $\operatorname{sn}$.

Following \cite{CP1,KEM}, we introduce an approximation of
the unstable manifold as follows:
\[
	M = \{ (u^{h}(x),\, 0) \mid h=(h_1, h_2), \ 0 < h_1 < h_2 < 1 \},
\]
where $u^{h}(x)$ is defined by
\[
	u^{h}(x) =
	\left\{
	\begin{array}{ll}
		\phi^-(x ; h_0, h_1), & 0 \leq x \leq h_1,
		\\[1ex]
		\phi^+(x ; h_1, h_2), & h_1 \leq x \leq h_2,
		\\[1ex]
		\phi^-(x ; h_2, h_3), & h_2 \leq x \leq 1,
	\end{array}
	\right.
\]
with $h_0 = -h_1$ and $h_3 = 2-h_2$, and
$\phi^{+}(x; a, b)$ (resp.\ $\phi^{-}(x; a, b)$) denotes
the positive (resp.\ negative) solution of
\[
	\left\{
	\begin{array}{l}
		\ep^2 \phi_{xx} + \phi(1-\phi^2) = 0, \quad a < x < b,
		\\[1ex]
		\phi(a) = \phi(b) = 0.
	\end{array}
	\right.
\]
\begin{figure}[ht!]
	\centering
	\includegraphics[width=8cm]{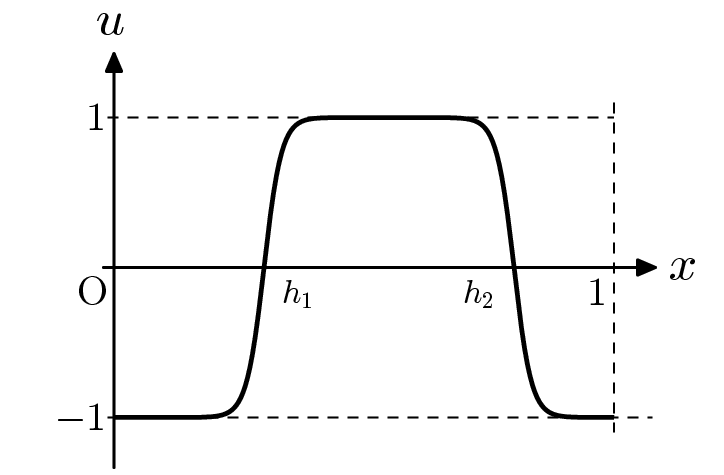}
	\caption{
		The profile of $u^h(x)$}
	\label{fig02}
\end{figure}

We can express $\phi^\pm(x ; a, b)$ 
in terms of the Jacobi elliptic function sn, i.e.,
\[
	\phi^\pm(x ; a, b)= \pm\sqrt{\frac{2k^{2}}{1+k^{2}}}\;
	\operatorname{sn}\!\left(\frac{x-a}{\varepsilon\sqrt{1+k^{2}}},\,k\right),
\]
where $k$ is determined by 
\[
	b - a =2 \ep \sqrt{1+k^{2}}\,K(k),
\]
and $$
K(k)=\displaystyle\int_{0}^{\pi/2}\frac{d\theta}{\sqrt{1-k^{2}\sin^{2}\theta}}
$$ is 
the complete elliptic integral of the first kind with modulus $k$.
Note that $\phi^\pm_x( m  ; a, b) = 0$, where
$m = (a+ b)/2$. This implies 
$u^{h}_x(0) = u^{h}_x(1) = 0$.

When $\ep \to 0$, by $k \to 1$, we have $\operatorname{sn}\to\tanh$, and
$K(k)\sim\log(4/\sqrt{1-k^{2}})$ (see, e.g., \cite[Section 19]{OLBC}). Moreover, 
$\phi^\pm(x ; a, b)$ has boundary layers of width $O(\varepsilon)$ at both endpoints,
and $\phi^\pm(x ; a, b)\approx \pm 1$ in the interior.
Near the endpoints $x=a$ and $x=b$, we have 
\[
\phi^\pm(x ; a, b) \approx \pm \tanh\!\left(\frac{x-a}{\sqrt{2}\,\varepsilon}\right)
\ \ \ \text{and} \ \ \ 
\phi^\pm(x ; a, b)
\approx\pm\tanh\!\left(\frac{b-x}{\sqrt{2}\,\varepsilon}\right),
\]
respectively.
This implies that 
$u^{h}(x) 
\approx  \tanh(x-h_1)/\sqrt{2}\,\ep$
near $x=h_1$ and 
$u^{h}(x) \approx \tanh(h_{2}-x)/\sqrt{2}\,\ep$
near $x=h_2$ (See, \cite[Lemma 3.2]{KEM}), 
and hence $u^{h}(x)$ behaves like a $C^2$-function 
around $x=h_1$ and $x=h_2$.

Noting \eqref{p3}, we suppose that 
$h_1=h_1(t)$ and $h_2=h_2(t)$ satisfy
\begin{equation}\label{p9}
\dis\int_0^1 u^{h} dx  = 0 \ \ \ \text{and} \ \ \ v=0,
\end{equation}
and that the dynamics of \eqref{h1} on $M$ is 
given by 
\[
	u^{h}_t = \mathcal{L}(u^{h})
\]
with \eqref{p9}, where $\mathcal{L}(u) = \ep^2 u_{xx} + u(1-u^2)$.
Then, we have
\[
	\dfrac{\del u^{h}}{\del h_1}\dfrac{dh_1}{dt}
	+ 	\dfrac{\del u^{h}}{\del h_2}\dfrac{dh_2}{dt}
	= \mathcal{L}(u^{h}).
\]
Noting $h_2 \approx h_1 + 1/2$ by \eqref{p9} (See, \cite[Lemma 3.3]{KEM}), we have
\[
	\dfrac{\del u^{h}}{\del h_1}\dfrac{dh_1}{dt}
	+ 	\dfrac{\del u^{h}}{\del h_2}\dfrac{dh_2}{dt}
	\approx
	\left(\dfrac{\del u^{h}}{\del h_1}
	+ 	\dfrac{\del u^{h}}{\del h_2} \right) 
	\dfrac{dh_1}{dt}
	\approx
	- \dfrac{\del u^{h}}{\del x} \dfrac{dh_1}{dt},
\]
because 
$u^{h}(x) 
\approx  \tanh(x-h_1)/\sqrt{2}\,\ep$
near $x=h_1$, and 
$u^{h} \approx \tanh(h_{2}-x)/\sqrt{2}\,\ep$
near $x=h_2$, while
$u^{h}(x)\approx\pm1$ away from $x=h_1$ and $x=h_2$.
Therefore, we have
\[
\dfrac{\del u^{h}}{\del x} \dfrac{dh_1}{dt} \approx - \mathcal{L}(u^{h}),
\]
which implies
\begin{equation}\label{p13}
	\dfrac{dh_1}{dt} \approx \dfrac{dh_2}{dt} 
	\approx
	- \dfrac{\lg \mathcal{L}(u^{h}), u^{h}_x \rg}{||u^{h}_x||^2}.
\end{equation}
We calculate the right hand side of \eqref{p13}.
By explicit calculations and $u^{h}_x(0) = u^{h}_x(1) = 0$, we have $||u^{h}_x||^2 \approx 4\sqrt{2}/(3\ep)$ (See, \cite[Lemma 3.4]{KEM}) and $\lg \ep^2 u^h_{xx}, u^h_x \rg = 0$. 
Moreover,
\[
	\begin{array}{l}
		\lg u^h(1-(u^h)^2),\, u^h_x \rg
		= \dis\int_{u^h(0)}^{u^h(1)} u(1-u^2)\, du
		\\[2ex]
		\quad = F(u^h(1)) - F(u^h(0))
		= -\dfrac{1}{4}\left(\dfrac{1-k_2^2}{1+k_2^2}\right)^2
		+ \dfrac{1}{4}\left(\dfrac{1-k_1^2}{1+k_1^2}\right)^2,
	\end{array}
\]
where $F(u) = -(1-u^2)^2/4$, and
$k_1$ and $k_2$ are determined by 
$$
h_1 = \ep\sqrt{1+k_1^2}\,K(k_1)
\ \ \
\text{and} \ \ \ 1-h_2 = \ep\sqrt{1+k_2^2}\,K(k_2), 
$$
respectively.
Since $1-k_1^2 \approx 16e^{-\sqrt{2}h_1/\ep}$ and
$1-k_2^2 \approx 16e^{-\sqrt{2}(1-h_2)/\ep}$ by $K(k)\approx\log(4/\sqrt{1-k^{2}})$, we have
\[
\lg u^h(1-(u^h)^2),\, u^h_x \rg = 16e^{-2\sqrt{2}h_1/\ep} - 16e^{-2\sqrt{2}(1-h_2)/\ep}.
\]
Thus, we obtain 
\begin{equation}\label{p16}
	\dfrac{dh_1}{dt} \approx \dfrac{dh_2}{dt} 
	\approx
	6\sqrt{2}\ep( e^{-2\sqrt{2}(1-h_2)/\ep}-e^{-2\sqrt{2}h_1/\ep}),
\end{equation}
where $h_2 \approx h_1 + 1/2$. This equation can give the dynamics of
\eqref{h1} on the local unstable manifold of $(u^2(x ; \ep),  v^2(\ep))$.

\begin{remark}\label{rem1} \rm
As shown in \cite{KEM}, the dynamics of two-layered solutions for the shadow system
of activator-inhibitor type with a cubic nonlinearity such as \eqref{p1}
can be described by \eqref{p16}.
In that system, a constraint such as \eqref{p9} approximately holds
in the final stage of the time evolution, in which solutions converge
to a stable single-layered stationary solution.
Moreover, our numerical simulations in Subsection~\ref{sim} support the claim that \eqref{p16}
also describes the dynamics of two-layered solutions for the mass-conserving shadow system \eqref{h1}.
We expect that this claim can be justified mathematically in the same way as in \cite{KEM},
and we leave this for future work.	
\end{remark}

\subsection{Comparison between shadow system and full system }

The two-layered stationary solutions $(u^2(x;\ep), v^2(\ep))$ of the shadow system \eqref{h1}
are constructed from a single-layered stationary solution given by Theorem~\ref{th1}
by using the folding up principle.
Similarly, for the full system \eqref{h2}, we can construct two-layered stationary solutions
corresponding to $(u^2(x;\ep), v^2(\ep))$
from a single-layered stationary solution given by \cite[Theorem 1.1]{KTI}.
Here, we compare the dynamics around
stationary solutions of \eqref{h1} and \eqref{h2}
by a heuristic argument.

Since any smooth stationary solution of \eqref{h2} satisfies
$\ep^2 u(x) + D v(x) \equiv \mathrm{const}$ by the Neumann boundary conditions,
we suppose that solutions moving very slowly around stationary solutions
satisfy $\ep^2 u + D v = w(t)$.
Then $v = (w - \ep^2 u)/D$.
Substituting this into the conservation law
\[
\int_0^1 (u + v)\, dx = \xi,
\]
which corresponds to \eqref{a5}, we have
\[
w = D(\xi - \bar{u}) + \ep^2 \bar{u},
\]
where
\[
\bar{u} = \int_0^1 u\, dx
\quad \text{and} \quad
\bar{v} = \int_0^1 v\, dx.
\]
Therefore, $v = \xi - \bar{u} - \ep^2(u-\bar{u})/D$.
Substituting this into the first equation of \eqref{h2}, we have
\[
u_t = \ep^2 u_{xx} + u(1-u^2) + \xi - \bar{u} - \ep^2(u-\bar{u})/D.
\]
Noting that $\bar{u} + \bar{v} = \xi$, we can rewrite this as
\begin{equation}\label{xx1}
u_t = \ep^2 u_{xx} + u(1-u^2) + \bar{v} - \ep^2(u-\bar{u})/D.
\end{equation}
Since the correction term $\ep^2(u-\bar{u})/D$ is of order $O(\ep^2/D)$,
\eqref{xx1} suggests that the dynamics around stationary solutions of \eqref{h2}
is approximated by that of \eqref{h1}
for sufficiently small $\ep > 0$ and sufficiently large $D$.

However, this argument is not sufficient for solutions moving with speed $O(e^{-C/\ep})$.
In fact, the correction term $\ep^2(u-\bar{u})/D$ is much larger than $e^{-C/\ep}$
for fixed $D$, so we cannot conclude from this argument alone that solutions of \eqref{h2}
move with speed $O(e^{-C/\ep})$ near the two-layered stationary solution.
Therefore, precise numerical simulations are necessary
to compare the dynamics of \eqref{h1} and \eqref{h2},
which we present in the next subsection.

\subsection{Numerical simulations}\label{sim}

We numerically solve \eqref{h1} and \eqref{h2} to study the dynamics
around the two-layered stationary solutions.
We use centered finite differences on a uniform spatial grid and
the first-order implicit--explicit (IMEX) Euler method \cite{ARW} for time stepping,
in which the diffusion terms are treated implicitly and the reaction terms explicitly.
The nonlocal integral in \eqref{h1} is evaluated by the composite trapezoidal rule.
In both systems, the scheme conserves the discrete total mass,
that is, the trapezoidal approximation of $\int_0^1 (u+v)\,dx$, in exact arithmetic.
We use $\Delta x = 2^{-9}$ and $\Delta t = 0.05$,
and we have confirmed that the numerical results for \eqref{h1} and \eqref{h2} remain unchanged
under refinement of the spatial grid and the time step.

The positions of the two layers, $h_1$ and $h_2$, are evaluated numerically
as the zeros of the $u$-component, obtained by linear interpolation of
the numerical solution on the grid $x_i = i\,\Delta x$ and $t^j = j\,\Delta t$:
\begin{equation}\label{position}
h_k(t^j) = x_i - \frac{u_i^j \, \Delta x}{u_{i+1}^j - u_i^j},
\quad u_i^j u_{i+1}^j < 0 \quad (k=1,2).
\end{equation}
The velocity of each layer is computed as
\begin{equation}\label{speed}
	\dot{h}_k(t^j) = \frac{h_k(t^{j+1}) - h_k(t^{j-1})}{2 \Delta t}.
\end{equation}

In our numerical simulations, the initial condition of the $u$-component
has two layers located at $h_1 = 1/4 + \delta$ and $h_2 = h_1 + 1/2$
for a sufficiently small $\delta>0$, and
that of the $v$-component is $v \equiv 0$.
This initial condition corresponds to a point $(u^h, 0) \in M$ satisfying the constraint \eqref{p9}.
Unless otherwise stated, we set $\ep = 0.04$ and $\delta = 0.01$.

\begin{figure}[ht!]
	\centering
	\includegraphics[width=12cm]{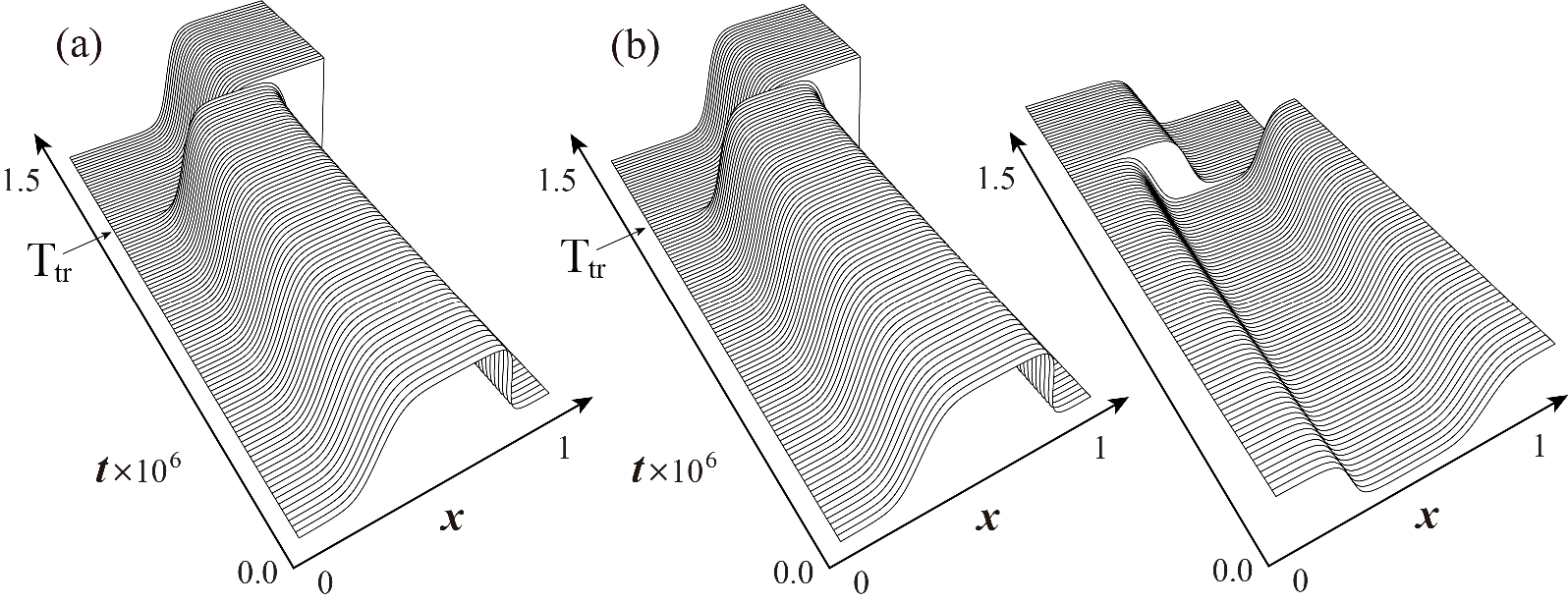}
	\caption{
		The spatio-temporal patterns of the $u$-component for the shadow system \eqref{h1}
		and the full system \eqref{h2} with $D = 1000$ are shown in panels (a) and (b),
		respectively, where $\ep = 0.04$.
		In both systems, the initial two-layered pattern, with layers at
		$h_1 = 1/4 + \delta$ and $h_2 = h_1 + 1/2$ ($\delta = 0.01$),
		eventually approaches a single-layered pattern.
		The transition occurs at $T_{tr} = 1089837.5$ in (a) and
		at $T_{tr} = 1089864.2$ in (b).
		The rightmost panel shows the profile of the $v$-component for the full system \eqref{h2}.	
	}
	\label{fig03}
\end{figure}

Fig.~\ref{fig03} shows that the two-layered solutions move to the right and converge to a single-layered stationary solution. 
Visually, the $u$-component profiles of  the shadow \eqref{h1} and full system \eqref{h2} are indistinguishable.

Table~\ref{tab02} shows that, for $\ep = 0.04$, the position $h_2$ of the right layer in \eqref{h1} and \eqref{h2},
estimated by \eqref{position}, is well approximated by the solution of \eqref{p16}
until the layer comes close to the boundary.
The same holds for the other tested values of $\ep$ in $0.03 \lesssim \ep \lesssim 0.09$.
Note that, although the mathematical analysis suggests that $D$ should be sufficiently large,
\eqref{p16} remains a good approximation for a certain range of $D$ in the simulations. 
This reflects the fact that the correction term
on the right-hand side of \eqref{xx1} is of order $O(\ep^2/D)$,
which is small for the values of $\ep$ used in the simulations.

\begin{table}[ht!]
	\centering
	\begin{tabular}{r|cccc}
		\hline
		& \multicolumn{2}{c}{full system \eqref{h2}}
		& shadow system  \eqref{h1} & ODE  \eqref{p16} \\
		$t$ & $D=1$ & $D=1000$ & $D\to\infty$ & \\
		\hline
		$0$    & 0.760000 & 0.760000 & 0.760000 & 0.760000 \\
		$10^2$ & 0.760001 & 0.760001 & 0.760001 & 0.760001 \\
		$10^4$ & 0.760106 & 0.760108 & 0.760108 & 0.760110 \\
		$10^6$ & 0.790695 & 0.794013 & 0.794017 & 0.797190 \\
		\hline
	\end{tabular}
	\caption{Comparison of the position $h_2$ of the right layer for the full system \eqref{h2}
		and the shadow system \eqref{h1} with that for the ODE \eqref{p16}, where $\ep = 0.04$.
		The ODE values are computed from \eqref{p16} with $h_1(0)=0.26$
		and $h_2(0)= h_1(0) + 0.5$ (i.e., $\delta = 0.01$).
		The ODE solution reaches $h_2=1$ at $t \approx 1.07049 \times 10^6$.}	
	\label{tab02}
\end{table}

\begin{figure}[ht!]
	\centering
	\includegraphics[width=12cm]{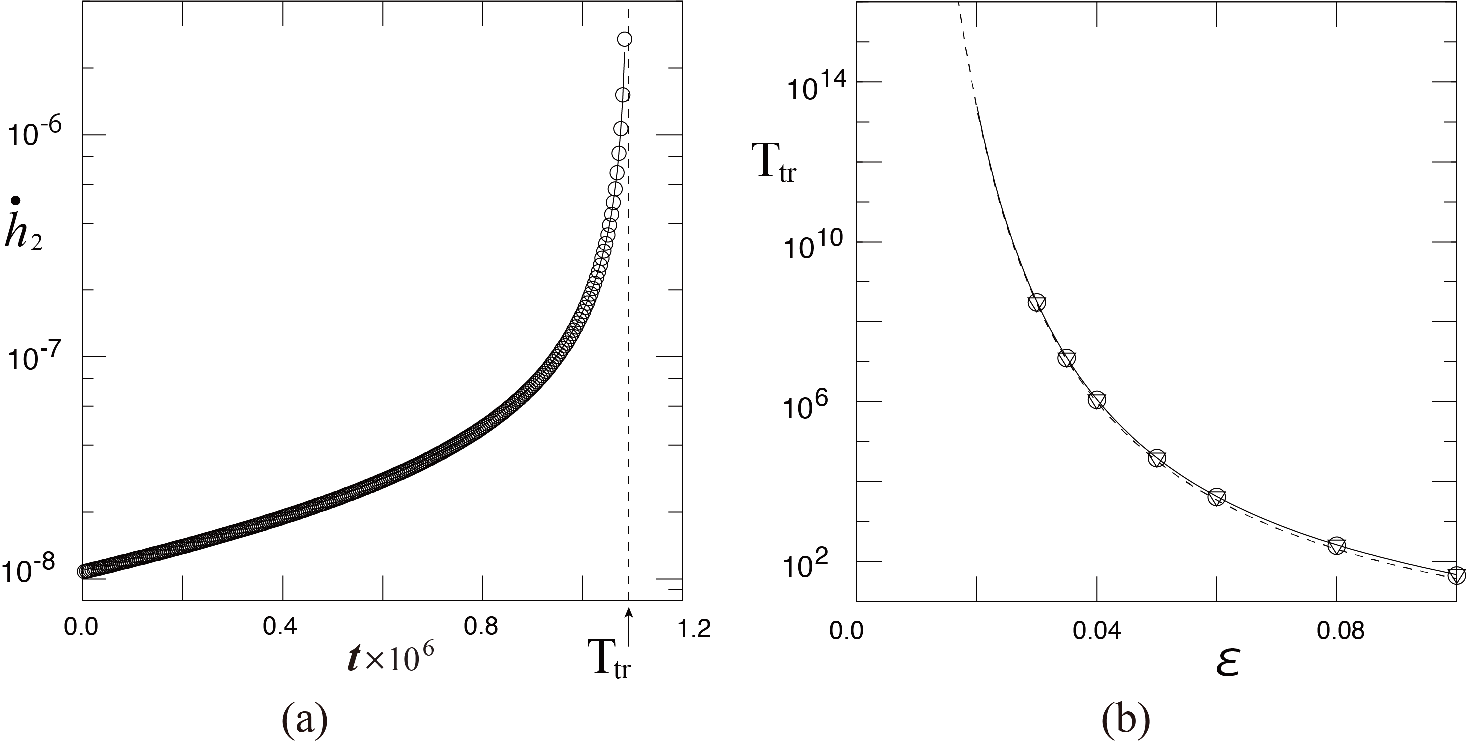}
	\caption{
		(a) Comparison of the layer velocity $\dot{h}_2$ for the shadow system \eqref{h1}
		with that of the ODE \eqref{p16} for $\ep = 0.04$.
		The solid curve shows the velocity computed from \eqref{p16},
		and the open circles show the velocity computed from \eqref{h1} with \eqref{speed}.
		(b) Comparison of the transition time $T_{\rm tr}$ from the two-layer to the one-layer solution
		for the systems \eqref{h1} and \eqref{h2}
		with the prediction \eqref{trtime} based on \eqref{p16}.
		The solid and dotted curves show the results obtained from \eqref{p16} and \eqref{trtime}, respectively,
		and the open circles and triangles show the results obtained from \eqref{h1} and \eqref{h2}, respectively.
	}
	\label{fig04}
\end{figure}

Fig.~\ref{fig04}(a) shows that the velocity $\dot{h}_2$ of the right layer in \eqref{h1},
estimated by \eqref{speed}, agrees with that given by \eqref{p16}.
We obtain essentially the same results for \eqref{h2}, and also for the left layer
in both \eqref{h1} and \eqref{h2}.
These results support the claim that the layer motion in \eqref{h1} and \eqref{h2}
can be described by \eqref{p16}.

Finally, we estimate the transition time from the two-layered solution to the single-layered solution
as the time at which $h_2$ reaches the boundary $x=1$.
Noting that $e^{-2\sqrt{2}\,h_1/\ep} \ll e^{-2\sqrt{2}(1-h_2)/\ep}$,
it follows from \eqref{p16} that
\[
	\dfrac{dh_2}{dt}
	\approx
	6\sqrt{2}\,\ep\, e^{-2\sqrt{2}(1-h_2)/\ep},
\]
which implies
\begin{equation}\label{trtime}
	T_{\rm tr} \sim \frac{1}{24} \exp \left( \frac{2 \sqrt{2}\, d^*}{\ep} \right)
\end{equation}
with $d^* = 1/4 - \delta$, the initial distance of $h_2$ from $x=1$.
We expect that \eqref{trtime} predicts
the transition time from the two-layer to the single-layer solution for \eqref{h1} and \eqref{h2}.

\begin{table}[ht!]
	\begin{center}
		\begin{tabular}{r|cccc}
			$\ep$ & \multicolumn{2}{c}{full system \eqref{h2}} & shadow system \eqref{h1} & prediction \\
			& $D=1$ & $D=1000$ & $D \to \infty$ & \eqref{trtime} \\ \hline
			0.10  & 47.6 & 45.5 & 44.4 & 3.70 $\times 10^1$ \\
			0.08  & 257.2 & 246.8 & 245.8 & 2.02 $\times 10^2$ \\
			0.06  & 4200.3 & 4061.0 & 4059.4 & 3.41 $\times 10^3$  \\
			0.05  & 39036.2 & 37912.4 & 37909.9 & 3.28 $\times 10^4$  \\
			0.04  & 1116603.1 & 1089864.2 & 1089837.5 & 9.77 $\times 10^5$ \\
			0.035 & 12335331.2 & 12071796.1 & 12071563.7 & 1.10 $\times 10^7$ \\
			0.03  & 306247657.0 & 299660348.0 & 299653407.9 & 2.80 $\times 10^8$
		\end{tabular}
		\caption{
		The transition time $T_{\rm tr}$ obtained from numerical simulations of
		the full system \eqref{h2} (with $D=1$ and $D=1000$) and the shadow system \eqref{h1} ($D \to \infty$),
		together with the prediction by \eqref{trtime}.
		}
		\label{trtab}
	\end{center}
\end{table}

Fig.~\ref{fig04}(b) shows the transition time $T_{\rm tr}$ from the two-layer
to the single-layer solution, estimated numerically for \eqref{h1} and \eqref{h2},
together with the predictions obtained from \eqref{p16} and \eqref{trtime}.
The difference between \eqref{h1} and \eqref{h2} is not visible on the logarithmic scale of the figure.
As the detailed numerical values are given in Table~\ref{trtab}, 
the transition time of the full system \eqref{h2} approaches that of the shadow system \eqref{h1} as $D$ is increased.
The deviation of the numerical transition times for \eqref{h1} and \eqref{h2}
from the value predicted by \eqref{trtime} is probably due to the fact
that the approximation \eqref{p16} becomes less accurate as the layer approaches the boundary.
Fig.~\ref{fig04}(b) also suggests that the numerical values of $T_{\rm tr}$ for both \eqref{h1} and \eqref{h2} 
agree well with the asymptotic form \eqref{trtime} as $\ep \to 0$, that is, as $T_{\rm tr} \to \infty$.

%
%

\subsection{Conjectures}

We have investigated the dynamics of the shadow system \eqref{h1}
around the normal two-layered solutions
in the case where the single-layered solution is stable for small $\ep > 0$.
Moreover, we have examined whether the dynamics of the full system \eqref{h2}
approaches that of \eqref{h1} as $D$ increases.
Although our results concern a specific cubic nonlinearity,
we propose some conjectures about the dynamics of multi-layered
solutions of \eqref{a1} and \eqref{a3} with a general nonlinearity.

\begin{conj}\label{con1}
	Let $\ep>0$ be sufficiently small.
	The mass-conserving shadow system \eqref{a3} has metastable patterns.
	More precisely, solutions of \eqref{a3} on the local unstable manifold
	of the normal $n$-layered stationary solution
	move with speed $O(e^{-C/\ep})$ for some constant $C>0$.
\end{conj}

\begin{conj}\label{con2}
	Let $\ep>0$ be sufficiently small.
	For sufficiently large $D$, the dynamics of the mass-conserving reaction-diffusion system \eqref{a1}
	is well approximated by that of \eqref{a3}.
	In particular, for each $n \geq 2$, the normal $n$-layered stationary solution of \eqref{a1} is
	unstable, and all its unstable eigenvalues are of order $O(e^{-C/\ep})$ for some constant $C>0$.
	Moreover, \eqref{a1} has metastable patterns,
	in which solutions move with speed $O(e^{-C/\ep})$ for some constant $C>0$.
\end{conj}

\section{Concluding remarks}\label{conclude}

In this paper, we have shown that the shadow system \eqref{a3} with bistable nonlinearity
has unstable stationary solutions with multiple internal transition layers,
all of whose unstable eigenvalues are exponentially small.
These solutions are constructed from a stationary solution with a single internal transition layer
by using the folding up principle.
The exponentially small unstable eigenvalues suggest that \eqref{a3}
has metastable patterns.
For two-layered patterns of \eqref{a3} with a cubic nonlinearity, we have formally derived
an explicit formula for the layer speed and confirmed it by precise numerical simulations.

Stationary solutions with multiple internal transition layers can also be constructed
for the original system \eqref{a1} in the same way as for the shadow system \eqref{a3}.
For these stationary solutions of \eqref{a1}, we expect that the linearized eigenvalue problem
has exactly the same number of exponentially small eigenvalues as that of \eqref{a3}.
However, determining the signs of these eigenvalues is quite delicate
with current methods of mathematical analysis.
For this reason, we have studied the shadow system instead of the original system.
The rigorous analysis of these eigenvalues for \eqref{a1}
is left for future work.

We should note that the dynamics of the original system and that of the shadow system
do not coincide in general.
For example, for reaction-diffusion systems of activator-inhibitor type, it was shown in \cite{N1}
that a stationary solution of the shadow system with multiple internal transition layers is unstable,
whereas the corresponding stationary solution of the original system is stable.
Therefore, we have compared the dynamics of the two systems
by precise numerical simulations, which confirm that
the dynamics of \eqref{a1} is well approximated by that of \eqref{a3}
for sufficiently large $D$.
We presume that this is due to the conservation law,
which distinguishes our system from the activator-inhibitor case. 

\vspace{3mm}

\no
{\bf Acknowledgments.} 
The first, second and third authors were supported 
in part by the JSPS KAKENHI Grant Numbers JP24K06864, 
JP24K06845 and 23K03209, respectively.

\end{document}